\documentclass[11pt]{article}
\usepackage[T1]{fontenc}
\usepackage[utf8]{inputenc}
\usepackage{lmodern}
\usepackage[a4paper,margin=1.15in]{geometry}
\usepackage{amsmath,amssymb,amsthm,mathtools,stmaryrd}
\usepackage{tikz-cd}
\usepackage{booktabs}
\usepackage{enumitem}
\usepackage[colorlinks=true,linkcolor=blue!50!black,citecolor=blue!50!black,urlcolor=blue!50!black]{hyperref}

\theoremstyle{plain}
\newtheorem{theorem}{Theorem}[section]
\newtheorem{proposition}[theorem]{Proposition}
\newtheorem{lemma}[theorem]{Lemma}
\newtheorem{corollary}[theorem]{Corollary}
\theoremstyle{definition}
\newtheorem{definition}[theorem]{Definition}

\newtheorem{question}[theorem]{Question}
\theoremstyle{remark}
\newtheorem{remark}[theorem]{Remark}

\newcommand{\Type}{\mathsf{Type}}
\newcommand{\El}{\mathsf{El}}
\newcommand{\Rezk}{\mathsf{Rezk}}
\newcommand{\Cart}{\mathsf{Cart}}
\newcommand{\Code}{\mathsf{Code}}

\newcommand{\Ptd}{\mathsf{Ptd}}

\newcommand{\base}{\mathsf{base}}
\newcommand{\Sone}{S^{1}}

\newcommand{\ext}[1]{\llbracket #1\rrbracket}
\newcommand{\tri}{\triangleleft}
\newcommand{\upup}{\upuparrows}
\newcommand{\yon}{\mathsf{y}}
\newcommand{\IR}{\mathcal{U}}
\newcommand{\Cl}{\overline{\mathcal{U}}}
\newcommand{\suc}{\mathsf{succ}}

\newcommand{\Unit}{\mathbf{1}}
\newcommand{\lsuc}{{+}1}

\title{A universe operator and a successor\\ for polynomial universes}
\author{Eric Makoto Schmid Jr.}
\date{December 2026}

\begin{document}
\maketitle

\begin{abstract}
Awodey's Martin-L\"of algebras are a type-theoretic counterpart of the
Zermelo--Fraenkel algebras of algebraic set theory, with one acknowledged gap:
they have no successor operation. Working with the polynomial universes of
Aberl\'e and Spivak in homotopy type theory, we study what a successor can be.
For a polynomial $p$ we consider Palmgren's universe operator, the
inductive-recursive universe $\IR(p)$ generated by $p$ under $\Unit$, $\Sigma$
and $\Pi$, and we introduce its \emph{univalent closure} $\Cl(p)$, defined by a
proposition-valued inductive predicate on the universe. We prove that $\Cl(p)$
is the initial univalent polynomial with unit, $\Sigma$- and $\Pi$-structures
under $p$, so that $\Cl$ is a closure operator; that the Rezk completion of
$\IR(p)$ embeds in $\Cl(p)$, with equality exactly when that completion is
closed under $\Sigma$ and $\Pi$; that equality holds for finitary $p$ and fails
for the polynomial of pointed types. The \emph{successor} of a polynomial $u$
is $\suc(u)=\Cl(u^{+})$, where $u^{+}$ adjoins a name for the type of positions
of $u$; it is the least univalent Martin-L\"of polynomial containing $u$ as an
internal family, and it is closed under the polynomial functor of $u$. Finally
we formulate a \emph{superuniverse structure} on a polynomial universe as a
single cartesian lens, on a par with the lenses for $\Sigma$ and $\Pi$, and
derive from it a universe operator and a successor on positions. Whether a
univalent superuniverse can be constructed is left open.
\end{abstract}

\section{Introduction}

A natural model of type theory \cite{Awodey18} is a map
$u\colon\dot U\to U$ whose polynomial endofunctor $P_u$ carries the type
formers: unit and $\Sigma$-types make $P_u$ a (pseudo)monad, and $\Pi$-types
make $u$ a (pseudo)algebra for it \cite{AwodeyNewstead}. Awodey \cite{AwodeyATT} abstracts
this into the notion of a \emph{Martin-L\"of algebra} and compares it with the
Zermelo--Fraenkel algebras of Joyal and Moerdijk \cite{JoyalMoerdijk}: a
ZF-algebra is a poset $V$ with small suprema and a successor
$s\colon V\to V$, the free one is the cumulative hierarchy with
$s(x)=\{x\}$, and membership is recovered as $x\mathrel{\varepsilon}y$ iff
$s(x)\le y$. The comparison is made, in Awodey's words, apart from the
``obviously missing successor operation'' \cite[Introduction]{AwodeyATT}.

In type theory the operation that produces a new universe from given data is
Palmgren's \emph{universe operator} \cite{Palmgren}: from a family $(A,B)$ it
builds a universe $U(A,B)$ containing codes for $A$ and for every $B(a)$ and
closed under the type formers, an instance of what are now called
inductive-recursive definitions \cite{DybjerSetzer99,DybjerSetzer03}; a \emph{superuniverse} is a universe
closed under this operator. The purpose of this note is to transport these
ideas to the setting of \emph{polynomial universes} \cite{AberleSpivak}, where
a model of type theory is a univalent polynomial in homotopy type theory
equipped with cartesian lenses for the type formers, and to see what survives
univalence.

\subsection*{Contributions}
Throughout, an \emph{ML-structure} on a polynomial consists of a unit
structure, a $\Sigma$-structure and a $\Pi$-structure.
\begin{itemize}[leftmargin=2em]
\item The inductive-recursive universe $\IR(p)$ has an ML-structure and maps
to every ML-structured polynomial under $p$
(Proposition~\ref{prop:ir}). It is not univalent.
\item The \emph{univalent closure} $\Cl(p)$ is univalent, has an ML-structure,
and is initial among univalent ML-structured polynomials under $p$
(Theorem~\ref{thm:closure}). Hence $\Cl$ is a closure operator whose fixed
points are exactly the univalent ML-structured polynomials
(Corollary~\ref{cor:closureop}).
\item There is a canonical cartesian lens $\Rezk(\IR(p))\to\Cl(p)$. It is an
equivalence if and only if $\Rezk(\IR(p))$ has $\Sigma$- and
$\Pi$-structures (Theorem~\ref{thm:compare}); this is the case when the fibres
of $p$ are finite sets, and it fails for $p=\Ptd$, where $\Cl(\Ptd)$ contains
an empty type and every type in $\Rezk(\IR(\Ptd))$ is inhabited
(Theorem~\ref{thm:separation}). So the univalent universe generated by $p$ is
not, in general, the Rezk completion of Palmgren's universe.
\item The successor $\suc(u)=\Cl(u^{+})$ is characterised by
$\Cart(\suc(u),v)\simeq\Code_v(U)\times\Cart(u,v)$ for univalent
ML-structured $v$; it contains names for $U$, for the total space of $u$, and
for $\ext{u}(X)$ whenever it contains $X$ (Theorem~\ref{thm:succ}).
\item A \emph{superuniverse structure} on a univalent ML-structured polynomial
$u$ is a cartesian lens $\mathbb U(u)\to u$
(Definition~\ref{def:super}). It is a property of $u$, it yields a universe
operator $Q\colon\ext{u}(U)\to U$ with decoding, internal universes with
$\Sigma$- and $\Pi$-structures, and a successor $s\colon U\to U$
(Proposition~\ref{prop:super}).
\end{itemize}

\subsection*{What is and is not claimed}
The constructions of $\Cl$ and $\suc$ and the theorems about them are complete.
They are a proposal for the successor at the level of
universes; we do not construct free Martin-L\"of algebras with successor in
the categorical setting of \cite{AwodeyATT}, and the existence of a univalent
superuniverse (Question~\ref{q:super}) is open.

\section{Preliminaries}

We use the notation and results of the companion note \cite{Companion}. A
polynomial $p=(A,B)$ is a type $A$ of positions with a family
$B\colon A\to\Type_\kappa$ of directions, and $\ext{p}(X)=\sum_{a:A}(B(a)\to X)$.
A cartesian lens $p\to q=(C,D)$ is a map $f\colon A\to C$ with equivalences
$D(f(a))\simeq B(a)$; the type of these is $\Cart(p,q)$, and we write
$p\le q$ when it is inhabited. With
$\Code_q(X)=\sum_{c:C}(D(c)\simeq X)$ we have
$\Cart(p,q)\simeq\prod_{a:A}\Code_q(B(a))$. A polynomial $u=(U,\El)$ is
\emph{univalent} if $\El$ is an embedding; then $\Code_u(X)$ and
$\Cart(p,u)$ are propositions. The Rezk completion $\Rezk(u)$ is the image of
$\El$ in the universe; it is the universal univalent polynomial under $u$.
Unit, $\Sigma$- and $\Pi$-structures are cartesian lenses $\yon\to u$,
$u\tri u\to u$ and $u\upup u\to u$ \cite{AberleSpivak}.

\begin{definition}
An \emph{ML-structure} on $u$ is a triple of a unit structure, a
$\Sigma$-structure and a $\Pi$-structure. A \emph{polynomial universe}, for
the purposes of this note, is a univalent polynomial with an ML-structure.
\end{definition}

\begin{lemma}\label{lem:codes}
Let $v$ be a polynomial with an ML-structure. Then $\Code_v(\Unit)$ is
inhabited, and for every type $A$ and family $B$ over $A$, at arbitrary
universe levels,
\begin{align*}
  \Code_v(A)&\to\Bigl(\prod_{x:A}\Code_v(B(x))\Bigr)\to\Code_v\Bigl(\sum_{x:A}B(x)\Bigr),\\
  \Code_v(A)&\to\Bigl(\prod_{x:A}\Code_v(B(x))\Bigr)\to\Code_v\Bigl(\prod_{x:A}B(x)\Bigr).
\end{align*}
\end{lemma}
\begin{proof}
Given $(a,e_A)$ and $c_B$, let $b(y)=\mathrm{pr}_1(c_B(e_A(y)))$ for
$y:D(a)$; apply the structure lens to the position $(a,b)$ and compose with
the equivalence induced by $e_A$ and the $\mathrm{pr}_2(c_B(e_A(y)))$.
\end{proof}

\section{The inductive-recursive universe}

\begin{definition}
For a polynomial $p=(A,B)$ let $\IR(p)=(V,T)$ be defined by
induction-recursion: $V$ has constructors
\[
  \iota\colon A\to V,\qquad \mathsf{one}:V,\qquad
  \sigma,\pi\colon\prod_{c:V}(T(c)\to V)\to V,
\]
and
\[
  T(\iota(a))=B(a),\quad T(\mathsf{one})=\Unit,\quad
  T(\sigma(c,d))=\sum_{x:T(c)}T(d(x)),\quad
  T(\pi(c,d))=\prod_{x:T(c)}T(d(x)).
\]
\end{definition}

\begin{proposition}\label{prop:ir}
$\IR(p)$ has an ML-structure whose lenses are identities on directions, and
$\iota$ is a cartesian lens $p\to\IR(p)$. For every polynomial $v$ with an
ML-structure, at any universe levels, there is a map
$\Cart(p,v)\to\Cart(\IR(p),v)$.
\end{proposition}
\begin{proof}
For the last claim define $\prod_{c:V}\Code_v(T(c))$ by recursion on $c$ using
Lemma~\ref{lem:codes}.
\end{proof}

\begin{remark}
In the language of Dybjer and Setzer \cite{DybjerSetzer03}, $(V,T)$ is the
initial algebra of the functor on families
$(U,T)\mapsto p+\yon+(U,T)\tri(U,T)+(U,T)\upup(U,T)$, whose algebra maps are
cartesian lenses that are identities on directions. Thus a $\Sigma$-structure
in the sense of \cite{AberleSpivak} is a weak form of an algebra structure for
the inductive-recursive code of $\Sigma$, and similarly for $\Pi$. We do not
use this.
\end{remark}

$\IR(p)$ is not univalent in general: already $\sigma(\mathsf{one},\lambda\_.\mathsf{one})$
and $\mathsf{one}$ are distinct codes for equivalent types.

\section{The univalent closure}

\begin{definition}
For a polynomial $p=(A,B)$ with $B\colon A\to\Type_\kappa$ let
$\mathsf{Cl}_p\colon\Type_\kappa\to\mathsf{Prop}$ be the least
proposition-valued predicate such that
\begin{enumerate}[label=(\roman*)]
\item $\mathsf{Cl}_p(B(a))$ for every $a:A$, and $\mathsf{Cl}_p(\Unit)$;
\item if $\mathsf{Cl}_p(X)$ and $\mathsf{Cl}_p(Y(x))$ for all $x:X$, then
$\mathsf{Cl}_p(\sum_{x:X}Y(x))$ and $\mathsf{Cl}_p(\prod_{x:X}Y(x))$.
\end{enumerate}
Formally $\mathsf{Cl}_p$ is a higher inductive family with one constructor for
each clause and a constructor making each $\mathsf{Cl}_p(X)$ a proposition.
The \emph{univalent closure} of $p$ is
\[
  \Cl(p)=\Bigl(\sum_{X:\Type_\kappa}\mathsf{Cl}_p(X),\ \mathrm{pr}_1\Bigr).
\]
\end{definition}

The point of building the truncation into the inductive definition, rather
than truncating afterwards, is that clause (ii) then holds without any appeal
to choice: the hypotheses are functions into propositions.

\begin{theorem}\label{thm:closure}
Let $p$ be a polynomial.
\begin{enumerate}[label=(\roman*)]
\item $\Cl(p)$ is univalent, has an ML-structure, and there is a cartesian
lens $\bar\iota\colon p\to\Cl(p)$.
\item For every univalent polynomial $v$ with an ML-structure, at any universe
levels, precomposition with $\bar\iota$ is an equivalence of propositions
\[
  \Cart(\Cl(p),v)\;\simeq\;\Cart(p,v).
\]
\end{enumerate}
\end{theorem}
\begin{proof}
(i) $\Cl(p)$ is a subuniverse, hence univalent, and the clauses of the
definition are the structure. (ii) Both sides are propositions since $v$ is
univalent. Given $l\colon p\to v$ we define
$\prod_{X}\mathsf{Cl}_p(X)\to\Code_v(X)$ by recursion on the derivation of
$\mathsf{Cl}_p(X)$: the clauses are handled by $l$ and by
Lemma~\ref{lem:codes}, and the truncation constructor is respected because
$\Code_v(X)$ is a proposition.
\end{proof}

\begin{corollary}\label{cor:closureop}
$\Cl$ is a closure operator on polynomials preordered by $\le$: we have
$p\le\Cl(p)$; $p\le q$ implies $\Cl(p)\le\Cl(q)$; and $\Cl(\Cl(p))\le\Cl(p)$.
A univalent polynomial $u$ satisfies $\Cl(u)\le u$ if and only if it has an
ML-structure, that is, if and only if it is a polynomial universe.
\end{corollary}
\begin{proof}
The lens $p\to\Cl(p)$ is $\bar\iota$. If $p\le q$ then $p\le\Cl(q)$, and
$\Cl(q)$ is a polynomial universe, so $\Cl(p)\le\Cl(q)$ by
Theorem~\ref{thm:closure}(ii); idempotence is the case $q=\Cl(p)$ applied to
the identity. If $u$ is a polynomial universe, apply
Theorem~\ref{thm:closure}(ii) to the identity of $u$. Conversely, if
$\Cl(u)\le u$ then, since also $u\le\Cl(u)$ and type formers respect
equivalences, the ML-structure of $\Cl(u)$ transfers to $u$.
\end{proof}

\section{Comparing the two universes}

By Proposition~\ref{prop:ir} and Theorem~\ref{thm:closure}(i) there is a
cartesian lens $\IR(p)\to\Cl(p)$, and by the universal property of the Rezk
completion it factors through a lens
\[
\begin{tikzcd}[column sep=large]
p \arrow[r,"\iota"] & \IR(p) \arrow[r,"\eta"] & \Rezk(\IR(p)) \arrow[r,"\rho"] & \Cl(p).
\end{tikzcd}
\]
Since both $\Rezk(\IR(p))$ and $\Cl(p)$ are univalent, $\rho$ exhibits the
former as a subuniverse of the latter.

\begin{theorem}\label{thm:compare}
For a polynomial $p$ the following are logically equivalent.
\begin{enumerate}[label=(\roman*)]
\item $\Cl(p)\le\Rezk(\IR(p))$, so that the two subuniverses coincide.
\item $\Rezk(\IR(p))$ has a $\Sigma$-structure and a $\Pi$-structure.
\end{enumerate}
They hold when the fibres of $\IR(p)$ are projective in the sense of
\cite{Companion}, and in particular when every fibre $B(a)$ of $p$ is a finite
set.
\end{theorem}
\begin{proof}
(ii)$\Rightarrow$(i): $\Rezk(\IR(p))$ is univalent, has a unit structure
inherited from $\IR(p)$, and receives $p$; apply Theorem~\ref{thm:closure}(ii).
(i)$\Rightarrow$(ii): type formers respect equivalences, so structures transfer
along a pair of cartesian lenses in opposite directions. For the last
statement use \cite[Theorem~4.6]{Companion}; if all $B(a)$ are finite sets
then so is every $T(c)$, by induction on $c$, and finite sets satisfy choice.
\end{proof}

\begin{theorem}\label{thm:separation}
Let $\Ptd$ be the polynomial of pointed types. Then:
\begin{enumerate}[label=(\roman*)]
\item every type $T(c)$ coded in $\IR(\Ptd)$ is pointed, so every type in
$\Rezk(\IR(\Ptd))$ is inhabited;
\item $\Cl(\Ptd)$ contains the empty type $\prod_{x:\Sone}(\base=x)$;
\item $\Rezk(\IR(\Ptd))$ has no $\Pi$-structure; hence there is no
cartesian lens from $\Cl(\Ptd)$ to $\Rezk(\IR(\Ptd))$.
\end{enumerate}
\end{theorem}
\begin{proof}
(i) By recursion on codes. (ii) $\Sone$ is pointed, and each $(\base=x)$ is
merely pointed, which suffices because $\mathsf{Cl}$ is proposition-valued;
the product has no element because the circle is not contractible.
(iii) By the characterisation of structures on Rezk completions
\cite[Theorem~4.3]{Companion}, a $\Pi$-structure would place
$\prod_{x:\Sone}(\base=x)$ in the image of $\IR(\Ptd)$, contradicting (i). The
second claim follows from Theorem~\ref{thm:compare}.
\end{proof}

So Rezk-completing Palmgren's universe does not in general produce a universe
closed under $\Pi$; the closure has to be taken univalently from the start.

\section{The successor of a polynomial}

\begin{definition}
Let $u=(U,\El)$ be a polynomial with $U:\Type_\ell$ and
$\El\colon U\to\Type_\kappa$, and let $\lambda=\max(\ell,\kappa)$. Let
$u^{+}$ be the polynomial with positions $\Unit+U$ and directions
\[
  u^{+}(\mathsf{inl}(\star))=U,\qquad u^{+}(\mathsf{inr}(a))=\El(a),
\]
both lifted to $\Type_\lambda$. The \emph{successor} of $u$ is
$\suc(u)=\Cl(u^{+})$, a subuniverse of $\Type_\lambda$.
\end{definition}

If $u$ is a subuniverse of $\Type_\kappa$ then $\ell=\kappa\lsuc$ and
$\suc(u)$ is a subuniverse of $\Type_{\kappa\lsuc}$.

\begin{theorem}\label{thm:succ}
Let $u=(U,\El)$ be a polynomial.
\begin{enumerate}[label=(\roman*)]
\item $\suc(u)$ is a polynomial universe.
\item $\suc(u)$ contains codes for $U$, for every $\El(a)$, and for the total
space $\sum_{a:U}\El(a)$. The codes for the $\El(a)$ form a cartesian lens
$u\to\suc(u)$, and $u$ is a family internal to $\suc(u)$: there is a position
$(c,d)$ of $\suc(u)\tri\suc(u)$ with $\suc(u)(c)\simeq U$ and
$\suc(u)(d(x))\simeq\El(x)$ over this equivalence.
\item $\suc(u)$ is closed under the polynomial functor of $u$: a code for $X$
yields a code for $\ext{u}(X)$. In particular $\suc(u)$ contains
$\ext{u}(U)$, the domain of the $\Sigma$- and $\Pi$-operations of $u$.
\item For every polynomial universe $v$, at any universe levels,
\[
  \Cart(\suc(u),v)\;\simeq\;\Code_v(U)\times\Cart(u,v).
\]
\end{enumerate}
\end{theorem}
\begin{proof}
(i) is Theorem~\ref{thm:closure}(i). (ii) and (iii) follow from the clauses
defining $\mathsf{Cl}$ and Lemma~\ref{lem:codes}, since
$\ext{u}(X)=\sum_{a:U}(\El(a)\to X)$. (iv) By
Theorem~\ref{thm:closure}(ii) the left-hand side is $\Cart(u^{+},v)$, and a
cartesian lens out of $u^{+}$ is a code for $U$ together with codes for all
$\El(a)$.
\end{proof}

\begin{remark}[The code for the index]
Palmgren's operator $U(A,B)$ contains a code for the index type $A$ in
addition to the codes for the $B(a)$. Theorem~\ref{thm:succ}(iv) says that, in
the univalent setting, this operator is the plain closure $\Cl$ applied to the
family reindexed over $\Unit+A$: nothing is lost by taking the code for the
index out of the definition of the operator.
\end{remark}

\begin{definition}
For polynomials $u$ and $v$ write $u\mathrel{\varepsilon}v$ if
$\suc(u)\le v$.
\end{definition}

By Theorem~\ref{thm:succ}(iv), for a polynomial universe $v$ we have
$u\mathrel{\varepsilon}v$ exactly when $v$ has a code for $U$ and $u\le v$. In
particular $u\mathrel{\varepsilon}\suc(u)$ and
$u\mathrel{\varepsilon}\suc(\suc(u))$. This is the relation between $s$ and
$\varepsilon$ in a ZF-algebra, with polynomial universes ordered by $\le$ in
place of the poset $V$. As for the singleton operation, there is no reason for
$\suc$ to be monotone: $u\le v$ does not provide a code for $U$ in
$\suc(v)$.

\begin{remark}
One expects that $\suc(u)\not\le u$ for every polynomial universe $u$, since a
lens $\suc(u)\to u$ would make $u$ a universe closed under $\Pi$ that contains
a code for a type equivalent to its own type of codes, and Girard's paradox in
the form of Hurkens \cite{Hurkens} should apply. We have not proved this.
\end{remark}

\section{Superuniverse structures}

The successor of the previous section raises the universe level. A successor
in the sense of a Martin-L\"of algebra should instead be an operation on the
positions $U$ of a single polynomial universe. Let $u=(U,\El)$ be a polynomial
universe with $\El\colon U\to\Type_\kappa$.

Every position $(a,b)$ of $\ext{u}(U)$ is an internal family and determines a
small polynomial $\mathsf{fam}(a,b)=(\El(a),\El\circ b)$. Since $b$ is a
cartesian lens $\mathsf{fam}(a,b)\to u$, Theorem~\ref{thm:closure}(ii) gives a
cartesian lens
\begin{equation}\label{eq:sub}
  \Cl(\mathsf{fam}(a,b))\longrightarrow u ,
\end{equation}
so the universe generated by an internal family is always a subuniverse of
$u$. What may fail is that this subuniverse is itself one of the types of $u$.

\begin{definition}\label{def:super}
Let $\mathbb U(u)$ be the polynomial with positions $\ext{u}(U)$ and directions
\[
  \mathbb U(u)(a,b)\;=\;\text{the type of positions of }\Cl(\mathsf{fam}(a,b)).
\]
A \emph{superuniverse structure} on $u$ is a cartesian lens
$\mathbb U(u)\to u$.
\end{definition}

The directions of $\mathbb U(u)$ live in $\Type_{\kappa\lsuc}$, those of $u$ in
$\Type_\kappa$; a superuniverse structure therefore asserts in particular that
every generated subuniverse is essentially small. Compare
$\Sigma[u]=u\tri u$ and $\Pi[u]=u\upup u$: the three structures have the same
positions and differ only in the type former applied to an internal family.

\begin{proposition}\label{prop:super}
Let $u$ be a polynomial universe.
\begin{enumerate}[label=(\roman*)]
\item Having a superuniverse structure is a proposition.
\item A superuniverse structure provides a universe operator
$Q\colon\ext{u}(U)\to U$ such that $\El(Q(a,b))$ is equivalent to the type
of positions of $\Cl(\mathsf{fam}(a,b))$, together with a decoding map
$t_{a,b}$ from $\El(Q(a,b))$ to $U$ obtained from \eqref{eq:sub}.
\item Let $\mathsf{int}(a,b)$ be the small polynomial
$(\El(Q(a,b)),\El\circ t_{a,b})$. There are cartesian lenses in both
directions between it and $\Cl(\mathsf{fam}(a,b))$. Hence it has $\Sigma$- and
$\Pi$-structures and receives a cartesian lens from $\mathsf{fam}(a,b)$.
\item There is a successor $s\colon U\to U$, sending $a$ to the code $Q$ of the
constant family at $a$ over the unit type of $u$; $\El(s(a))$ is the universe
generated by the single type $\El(a)$.
\end{enumerate}
\end{proposition}
\begin{proof}
(i) holds because $u$ is univalent. (ii) unfolds the definition: $Q$ is the
map on positions, the equivalences are the maps on directions, and $t_{a,b}$
is the composite of this equivalence with the position map of \eqref{eq:sub}.
(iii) One lens is the equivalence of (ii) on positions together with the
direction equivalences of \eqref{eq:sub}; the other uses its inverse.
Structures transfer along such a pair as in the proof of
Theorem~\ref{thm:compare}, and $\mathsf{fam}(a,b)$ maps to
$\Cl(\mathsf{fam}(a,b))$ by $\bar\iota$. (iv) is a definition.
\end{proof}

\begin{question}\label{q:super}
Can one construct, in homotopy type theory with induction-recursion or with
higher induction-recursion, a polynomial universe with a superuniverse
structure?
\end{question}

Two remarks on why this is not immediate. Palmgren's superuniverse is defined
by induction-recursion and is not univalent; its Rezk completion is a
candidate, but by Theorem~\ref{thm:separation} and the companion note
\cite{Companion} Rezk completion does not in general preserve closure under
$\Pi$ unless a choice condition holds. On the other hand the univalent closure
$\Cl$ is a predicate on a universe and is large; making it small is a
replacement-style question \cite{RijkeJoin,CavalloCoquand}. In the usual
set-theoretic semantics one expects a superuniverse structure on the full
universe $\Type_\kappa$ to require inaccessible cardinals to be unbounded
below $\kappa$, as for Palmgren's superuniverse.

\section{Further questions}

\begin{question}
Is $\Cl(p)$ essentially small when $p$ is small? For finitary $p$ it is, by
Theorem~\ref{thm:compare} and the join construction \cite{RijkeJoin}. In general this is the obstacle to
Question~\ref{q:super}.
\end{question}

\begin{question}
In the categorical setting of \cite{AwodeyATT}, is there a notion of
Martin-L\"of algebra with successor whose free algebras relate to the
universes $\suc^{n}(u)$, as the free ZF-algebra relates to the cumulative
hierarchy?
\end{question}

\begin{question}
Extend $\Cl$ and $\suc$ to identity types and to the remaining type formers of
Palmgren's operator, and determine for which $p$ the comparison lens
$\rho$ of Theorem~\ref{thm:compare} is an equivalence.
\end{question}

\end{document}